\documentclass[11pt]{amsart}

\usepackage{amssymb}
\usepackage{amsmath}
\usepackage{amsthm}
\usepackage{mathtools}
\usepackage{tikz-cd}
\usepackage[margin=25mm]{geometry}
\usepackage{color}
\usepackage{enumerate}
\usepackage{cite}
\usepackage[nodisplayskipstretch]{setspace}
\usepackage{placeins}
\usepackage{needspace}
\usepackage{array,tabularx}
\usepackage[T1]{fontenc}
\usepackage[utf8]{inputenc}

\definecolor{darkblue}{rgb}{0,0,0.6}
\usepackage[
  breaklinks,
  ocgcolorlinks,
  colorlinks=true,
  citecolor=darkblue,
  filecolor=darkblue,
  linkcolor=darkblue,
  urlcolor=darkblue
]{hyperref}
\usepackage[capitalize]{cleveref}
\hypersetup{
  pdftitle={Simple homotopy types of manifolds with abelian fundamental group},
  pdfauthor={John Nicholson}
}

\newcommand{\C}{\mathbb{C}}
\newcommand{\Q}{\mathbb{Q}}
\newcommand{\R}{\mathbb{R}}
\newcommand{\Z}{\mathbb{Z}}
\newcommand{\F}{\mathbb{F}}
\newcommand{\wt}{\widetilde}
\newcommand{\ol}{\overline}
\newcommand{\co}{\colon}
\newcommand{\simeqs}{\simeq_{\mathrm s}}
\newcommand{\I}{\mathcal I}
\newcommand{\J}{\mathcal J}
\newcommand{\Ncal}{\mathcal N}
\newcommand{\Sone}{\mathcal S_1}
\newcommand{\Stwo}{\mathcal S_2}
\newcommand{\E}{\mathcal E}
\newcommand{\tate}[2]{\widehat H^{#1}(C_2;#2)}

\DeclareMathOperator{\Aut}{Aut}
\DeclareMathOperator{\Hom}{Hom}
\DeclareMathOperator{\id}{id}
\DeclareMathOperator{\im}{Im}
\DeclareMathOperator{\coker}{coker}
\DeclareMathOperator{\Wh}{Wh}
\DeclareMathOperator{\TOP}{TOP}
\DeclareMathOperator{\hAut}{hAut}
\DeclareMathOperator{\SK}{SK}
\DeclareMathOperator{\Pic}{Pic}
\DeclareMathOperator{\ev}{ev}

\newtheorem{thm}{Theorem}[section]
\newtheorem{prop}[thm]{Proposition}
\newtheorem{lemma}[thm]{Lemma}
\newtheorem{corollary}[thm]{Corollary}
\newtheorem{thmx}{Theorem}

\theoremstyle{remark}
\newtheorem{remark}[thm]{Remark}

\crefname{thm}{Theorem}{Theorems}
\Crefname{thm}{Theorem}{Theorems}
\crefname{thmx}{Theorem}{Theorems}
\Crefname{thmx}{Theorem}{Theorems}
\crefname{prop}{Proposition}{Propositions}
\Crefname{prop}{Proposition}{Propositions}
\crefname{lemma}{Lemma}{Lemmas}
\Crefname{lemma}{Lemma}{Lemmas}
\crefname{corollary}{Corollary}{Corollaries}
\Crefname{corollary}{Corollary}{Corollaries}
\crefname{remark}{Remark}{Remarks}
\Crefname{remark}{Remark}{Remarks}

\newenvironment{clist}[1]
{\begin{enumerate}[\normalfont #1]}
{\end{enumerate}}

\numberwithin{equation}{section}
\renewcommand{\arraystretch}{1.4}

\makeatletter
\@namedef{subjclassname@2020}{%
  \textup{2020} Mathematics Subject Classification}
\makeatother

\title[Simple homotopy types and abelian fundamental groups]{Simple homotopy types of manifolds with\\abelian fundamental group}
\author{John Nicholson}
\address{Max Planck Institute for Mathematics, Vivatsgasse 7, 53111 Bonn, Germany}
\email{math@johnnynicholson.co.uk}
\date{}
\subjclass[2020]{Primary 57N65, 57Q10; Secondary 19D35, 19A31, 19J10.}

\begin{document}
\begin{abstract}
We give a complete classification of the finitely generated abelian groups for which homotopy equivalence and simple homotopy equivalence coincide for closed orientable smooth manifolds, in every even dimension at least ten. The proof uses an equivariant Bass--Heller--Swan decomposition and calculations of the surgery obstruction map, including a comparison of codimension-two Arf invariants. We also construct nonorientable examples with cyclic fundamental group. As part of the proof, we determine exactly when the first Nil-group of a finite abelian group ring vanishes: $NK_1(\Z H)=0$ if and only if $|H|$ is square-free. The nonvanishing argument uses first-order Dennis--Stein symbols to compare the rational character components of the group ring.
\end{abstract}
\maketitle
\vspace{-6mm}

\section{Introduction}
Simple homotopy equivalence plays a central role in the classification of manifolds through the $s$-cobordism theorem and surgery theory (see \cite{Mil66,Coh73,Ran92}). Introduced by Whitehead \cite{Whi41,Whi50}, it refines homotopy equivalence in the sense that a homotopy equivalence $f\co Y\to X$ of finite CW-complexes is simple if and only if its Whitehead torsion $\tau(f)\in\Wh(\pi_1X)$ vanishes. Lens spaces give examples of closed odd-dimensional manifolds which are homotopy equivalent but not simple homotopy equivalent.
For closed even-dimensional manifolds, the restrictions imposed by Poincar\'e duality make such examples more difficult to construct.

In joint work with Nagy and Powell \cite{NNP23}, we constructed the first pairs of closed even-dimensional manifolds which are homotopy equivalent but not simple homotopy equivalent. The fundamental groups of our examples all had the form $C_m \times \Z$, and we also determined exactly which of these groups occur as the fundamental groups of such examples. Our subsequent work \cite{NNP24} gives general existence criteria, including a characterisation of the fundamental groups for which examples can be chosen to be $h$-cobordant in sufficiently high dimensions. There remain cases in which the Whitehead group and its involution do not decide the problem, and hence where the image of the surgery obstruction map must also be determined.

The main purpose of this article is to classify the finitely generated abelian groups for which homotopy equivalence and simple homotopy equivalence coincide for closed orientable smooth manifolds of even dimension at least ten. Throughout the paper, manifolds are closed and connected unless stated otherwise, and $C_m$ denotes the cyclic group of order $m$. We will show:

\begin{thmx}\label[thmx]{main:A}
Let $n\geq10$ be even and let $G$ be a finitely generated abelian group. There exist closed orientable smooth $n$-manifolds $M$ and $N$ with fundamental group $G$ such that $M\simeq N$ but $M\not\simeqs N$ if and only if $G$ is not one of the following groups:
\begin{clist}{(i)}
\item a finite abelian group;
\item $C_m\times\Z$, where $m\in\{1,2,3,5,6,7,10,11,13,14,17,19\}$;
\item $C_m\times\Z^k$, where $m\in\{1,2,3,5,7,11,13,17,19\}$ and $k\geq2$.
\end{clist}
\end{thmx}

For finite abelian fundamental groups, we prove the stronger statement that every homotopy equivalence between closed orientable smooth even-dimensional manifolds is simple, in dimensions at least six (see \cref{thm:finite}). The proof requires the surgery obstruction map, since the Whitehead group and its involution alone do not force the torsion to vanish.

The orientability assumption cannot be omitted. Although \cref{main:A} rules out examples with finite abelian fundamental group, we show that such examples can exist for nonorientable manifolds.

\begin{thmx}\label[thmx]{main:B}
Let $n\geq10$ be even and let $a\geq3$. There exist closed nonorientable smooth $n$-manifolds $M$ and $N$ with fundamental group $C_{2^a}$ such that $M\simeq N$ but $M\not\simeqs N$. The manifolds can be chosen to be $h$-cobordant.
\end{thmx}

The examples are constructed from sphere bundles over orientable $4$-manifolds. The different orientation characters of the base and total space allow a Bass unit to give nonzero $h$-cobordism torsion, whilst the torsion formula for generalised doubles \cite{NNP24} shows that every self-homotopy equivalence of the total space is simple (see \cref{sec:nonorientable}).

\subsection{Outline of the proof}\label{subsec:outline}
Fix an even integer $n\geq10$. Our starting point is the description of simple homotopy types in terms of the Whitehead group developed in \cite{NNP23,NNP24}. Equip $\Wh(G)$ with the involution $x\mapsto\ol x$ induced by $g\mapsto g^{-1}$, and put
\[
\I_n(G)=\{x-(-1)^n\ol x\mid x\in\Wh(G)\},\quad
\J_n(G)=\{x\in\Wh(G)\mid x=-(-1)^n\ol x\}.
\]
Poincar\'e duality places the torsion of a homotopy equivalence of orientable $n$-manifolds with fundamental group $G$ in $\J_n(G)$; the natural equivalence associated to an $h$-cobordism has torsion in $\I_n(G)$. Thus $\J_n(G)=0$ rules out the examples sought in \cref{main:A}.

For the converse, a nonzero torsion must be distinguished from the torsions of self-homotopy equivalences. In \cref{sec:torsion} we construct, for every infinite finitely presented group $G$, a closed orientable smooth $n$-manifold $M$ with $\pi_1(M)=G$ and
\[
T(M)=\{\tau(f)\mid f\in\hAut(M)\}=\{0\}.
\]
This uses the product construction of \cite[Theorem~7.6]{NNP24} to extend the realisation result of \cite[Theorem~A]{NNP24} to dimension ten for infinite $G$. Consequently, $\I_n(G)\neq0$ gives $h$-cobordant manifolds with different simple homotopy types (\cref{cor:infinite-realisation}). A second existence criterion comes from the Rothenberg map
\[
\psi\co L^h_{n+1}(\Z G)\longrightarrow
\J_n(G)/\I_n(G)\cong\widehat H^{n+1}(C_2;\Wh(G)).
\]
If $\psi\neq0$, examples exist by \cite[Theorem~7.3]{NNP24}, recalled in \cref{prop:surgeryfacts}\,(ii).

To compute these obstructions, write $G=H\times\Z^k$, where $H$ is finite abelian. In \cref{sec:BHS} we determine the involution on the Bass--Heller--Swan decomposition \cite{BHS64,Bass68}, obtaining
\[
\Wh(G)\cong\Wh(H)\oplus P_H^{\,k}
\oplus E_H^{\,\binom{k}{2}}\oplus\E(\Ncal_k).
\]
Here $P_H=\wt K_0(\Z H)$ carries the involution $[P]\mapsto-[P^*]$, $E_H=K_{-1}(\Z H)$ carries the involution induced by two Laurent suspensions, and $\E(A)=A\oplus A$ has the exchange involution. The group $\Ncal_k=\Ncal_k(\Z H)$ is a direct sum of iterated $NK_1$- and $NK_0$-groups; its multiplicities are specified in \eqref{eq:Nilpackage}, and $\Ncal_0=0$. Since the involution on $\Wh(H)$ is trivial \cite{Bak77}, \cref{cor:IJdecomp} gives
\[
\begin{aligned}
\I_n(G)&\cong\I_n(P_H)^k\oplus\I_n(E_H)^{\binom{k}{2}}\oplus\Ncal_k,\\
\J_n(G)&\cong\Wh(H)[2]\oplus\J_n(P_H)^k
\oplus\J_n(E_H)^{\binom{k}{2}}\oplus\Ncal_k.
\end{aligned}
\]
The notation $\Wh(H)[2]$ denotes the subgroup annihilated by two. Each exchange summand contributes equally to $\I_n$ and $\J_n$, and hence contributes nothing to their quotient. In particular, $NK_1(\Z H)\neq0$ implies $\I_n(H\times\Z^k)\neq0$ for every $k\geq1$.

The results needed to complete the classification are summarised in \cref{tab:outline}. In each positive case, nonvanishing of $\I_n$ or $\psi$ gives examples by the realisation criteria above. The rows exhaust the finitely generated abelian groups, so these calculations imply \cref{main:A}.

\begin{table}[!htbp]
\centering
\small
\setlength{\tabcolsep}{3pt}
\renewcommand{\arraystretch}{1.18}
\setlength{\extrarowheight}{2pt}
\begin{tabularx}{\textwidth}{|>{\raggedright\arraybackslash}p{0.30\textwidth}|>{\raggedright\arraybackslash}X|>{\centering\arraybackslash}p{0.11\textwidth}|>{\raggedright\arraybackslash}p{0.22\textwidth}|}
\hline
Group $G=H\times\Z^k$ & Calculation & Examples & Reference\\
\hline
$k=0$ & Surgery excludes the possible nonzero $\Wh(H)[2]$-torsions & No & \cref{thm:finite}\\
\hline
$k\geq1$, $|H|$ not square-free & $NK_1(\Z H)\neq0$, hence $\I_n(G)\neq0$ & Yes & \cref{main:C}\\
\hline
Infinite groups in \cref{main:A}(ii)--(iii) & $\J_n(G)=0$ & No & \cref{prop:cyclicpic,prop:smallnegative}\\
\hline
$H=C_{15}$ or $C_{29}$, $k\geq1$ & $\psi\neq0$ & Yes & \cref{prop:psi}\\
\hline
$H=C_m$, $m=6,10,14$, $k\geq2$ & $\I_n(E_H)\neq0$ & Yes & \cref{prop:smallnegative}\\
\hline
All remaining infinite groups & $H=C_m$ of square-free order and $\I_n(P_H)\neq0$ & Yes & \cref{prop:cyclicpic}\\
\hline
\end{tabularx}
\vspace{5pt}
\caption{The calculations which complete \cref{main:A}, for even $n\geq10$. The obstruction subgroups are assembled using \cref{cor:IJdecomp}; the positive rows use \cref{cor:infinite-realisation} or \cref{prop:surgeryfacts}\,(ii).}
\label{tab:outline}
\end{table}

For square-free $|H|$, the group $H$ is cyclic and the Nil-terms vanish \cite{Har87}. \Cref{sec:cyclic} uses the projective-class-group calculations of \cite[Section~11]{NNP23}, following Bass--Murthy \cite{BM67}, and the negative $K$-groups recorded by Lehner \cite{Leh24}, based on Carter \cite{Car80}. The orders $6,10,14$ distinguish the two lists in \cref{main:A} because the negative summand first appears when $k=2$.

The finite-group case requires surgery rather than the vanishing of $\J_n(H)=\Wh(H)[2]$. Bak's change-of-decoration result \cite{Bak76} gives $\psi=0$, and Taylor--Williams' calculations \cite{TW80} show that the surgery-obstruction image meets the kernel of change of decoration trivially. The key input is the equality $\ker\kappa_2^s(H)=\ker\kappa_2^h(H)$ for the codimension-two Arf invariants; the simply connected part of the obstruction is detected by augmentation. In \cref{sec:finite} we derive this comparison from \cite[Lemma~5.2 and Theorem~5.5]{TW80}, following \cite[Section~7]{JK15}; see also \cite[Lemma~4.10]{KNV25}. It follows that no nonzero element of $\Wh(H)[2]$ occurs as a homotopy-equivalence torsion. When $\Wh(H)[2]\neq0$, these groups have type~IIIa in \cite[Table~1]{NNP24}: $\I_n=0$, $\J_n\neq0$ and $\psi=0$. \cref{thm:finite} supplies the negative answer left open there, for finite abelian groups in the even dimensions under consideration. For infinite finitely generated abelian groups, the table instead shows that the necessary condition $\J_n(G)\neq0$ is sufficient for the existence of examples.

\FloatBarrier

\subsection{Nil-groups of finite abelian groups}
We now state the Nil-group calculation used in \cref{tab:outline}. For a ring $R$, write $NK_i(R)=\ker(K_i(R[t])\xrightarrow{\ev_0}K_i(R))$.

\Needspace{8\baselineskip}
\begin{thmx}\label[thmx]{main:C}
Let $H$ be a finite abelian group. Then
\[
NK_1(\Z H)=0\quad\Longleftrightarrow\quad |H|\text{ is square-free}.
\]
For every odd prime $p$, there is a surjective homomorphism of abelian groups
\[
NK_1(\Z[C_p\times C_p])\longrightarrow\F_p[t]^{\,p-1}.
\]
\end{thmx}

Martin \cite{Mar75} proved vanishing for finite abelian groups of square-free order and nonvanishing for cyclic groups of odd prime-square order. He also showed that an epimorphism of finite abelian groups induces an epimorphism on $NK_1$. Harmon \cite{Har87} extended the square-free vanishing to arbitrary finite groups and to iterated Nil-groups (see also \cite{HL12}). Together with Weibel's calculations for $C_4$ and $C_2\times C_2$ \cite{Wei09}, these results reduce the remaining cases to $C_p\times C_p$ for odd primes $p$. The quotient in \cref{main:C} proves nonvanishing for these groups and completes the criterion.

The proof uses Martin's Mayer--Vietoris sequence for subdirect orders \cite[Theorems~1.4 and~1.5]{Mar75} and the first-order description of relative $K_2$. The latter comes from van der Kallen's calculation for dual numbers \cite{vdK71} and the relative Dennis--Stein presentations of van der Kallen--Maazen--Stienstra and Keune \cite{KMS75,Keu78}, in the formulation of \cite[III, Theorem~5.11.1 and Exercise~5.14]{Wei13}.

To explain the quotient, let $x$ and $y$ generate $C_p\times C_p$. Each of the $p+1$ nontrivial rational character components of $\Z[C_p\times C_p]$ is a copy of $\Z[\zeta_p]$, and reduction modulo $(\zeta_p-1)^2$ maps it onto the dual numbers $\F_p[\varepsilon]/(\varepsilon^2)$. The first-order description of relative $K_2$ gives a homomorphism from $NK_2$ of the dual numbers onto $\F_p[t]$, so the components together give $p+1$ coordinates. On the group ring these coordinates see only the two-dimensional space spanned by the images of $x-1$ and $y-1$. The remaining $p-1$ coordinates are seen on the maximal order but not on the group ring, and the boundary map of the conductor square carries them to a quotient of $NK_1$. Explicit Dennis--Stein symbols show that every element of this quotient is realised. The construction is given in \cref{sec:nil}.

For \cref{main:A}, this settles the infinite groups whose torsion subgroup has order which is not square-free. The remaining infinite groups have the form $C_m\times\Z^k$ with $m$ square-free, and are treated in \cref{sec:cyclic} as described after \cref{tab:outline}.

\subsection*{Acknowledgements}
The author is supported by the Max Planck Institute for Mathematics. He would like to thank Wolfgang L\"uck for his notes on the Bass--Heller--Swan decomposition and involutions, written in response to a question concerning \cref{sec:BHS}. In particular, Wolfgang L\"uck pointed out \cref{prop:lueck} and supplied the argument for its proof.
He would also like to thank Csaba Nagy and Mark Powell for useful conversations, and Mark Powell for his comments on the manuscript.

\subsection*{Declaration of AI usage}
This project began several years before the widespread use of AI tools for mathematical research, and accordingly the overall strategy as well as the vast majority of the proofs were developed without AI assistance. ChatGPT (GPT-6 Astra) was subsequently used to assist with the Nil-group nonvanishing argument in \cref{sec:nil}, to prepare and revise the manuscript, and to check details of the proofs. We also used Claude Opus 5.5 for proofreading. The author is responsible for the final text and for the correctness of all statements and arguments.

\section{Whitehead torsion and geometric realisation}\label{sec:torsion}

We recall the torsion obstructions used in \cref{main:A} and then prove the realisation result needed in dimension ten.
For the remainder of this article, we will assume that rings have an identity, ring homomorphisms preserve the identity, and that modules are left modules. Projective modules are assumed to be finitely generated whenever they represent classes in $K_0$. We write the $K$-groups and Whitehead groups additively; in particular, an inverse matrix represents the negative of its class.

Recall that the Whitehead group of a group $G$ is $\Wh(G)=K_1(\Z G)/\{\pm g\mid g\in G\}$. For a group $G$ and a homomorphism $w\co G\to\{\pm1\}$, let $\Wh(G,w)$ denote $\Wh(G)$ equipped with the involution induced by
\[
\sum_g a_g g\longmapsto\sum_g a_gw(g)g^{-1}.
\]
On a matrix this involution includes transposition. We write it as $x\mapsto\ol x$, and put
\begin{equation}\label{eq:IJ}
\I_n(G,w)=\{x-(-1)^n\ol x\mid x\in\Wh(G)\},\quad
\J_n(G,w)=\{x\in\Wh(G)\mid x=-(-1)^n\ol x\}.
\end{equation}
Thus $\I_n(G,w)\subseteq\J_n(G,w)$ and
\[
\J_n(G,w)/\I_n(G,w)\cong\tate{n+1}{\Wh(G,w)}.
\]
We omit $w$ when it is trivial. The same notation $\I_n(A)$ and $\J_n(A)$ will be used for an abelian group $A$ with involution.

\subsection{The torsion obstructions}
If $f\co N\to M$ is a homotopy equivalence of $n$-manifolds, then
\begin{equation}\label{eq:manifoldduality}
\tau(f)=-(-1)^n\ol{\tau(f)}.
\end{equation}
Here $\pi_1(N)$ is identified with $\pi_1(M)$ using $f$, and the involution uses the orientation character of $M$. For a finite CW-complex $M$, put
\[
T(M)=\{\tau(f)\mid f\in\hAut(M)\}\subseteq\Wh(\pi_1M).
\]
Here $\hAut(M)$ denotes the homotopy classes of self-homotopy equivalences of $M$. The set $T(M)$ need not be a subgroup. We use the standard composition, sum and duality formulae for Whitehead torsion (see \cite{Coh73,Mil66} and \cite[Section~2]{NNP24}). The following lemma explains why we need a torsion outside $T(M)$, rather than just a nonzero torsion.

\begin{lemma}\label[lemma]{lem:hcob}
Let $M$ be a smooth $n$-manifold, $n\geq5$, with fundamental group $G$ and orientation character $w$. If
\[
\I_n(G,w)\setminus T(M)\neq\varnothing,
\]
then there is a smooth manifold $N$ which is $h$-cobordant to $M$ but is not simple homotopy equivalent to $M$.
\end{lemma}

\begin{proof}
Choose $v\in\I_n(G,w)\setminus T(M)$. The realisation part of the $s$-cobordism theorem provides an $h$-cobordism whose natural homotopy equivalence $h\co N\to M$ has torsion $v$. Indeed, if its torsion relative to $M$ is $x$, the torsion of $h$ is $-x+(-1)^n\ol x$, and $x$ can be chosen arbitrarily. If $s\co N\to M$ were a simple homotopy equivalence, then $h\circ s^{-1}$ would be a self-homotopy equivalence of $M$ of torsion $v$, a contradiction.
\end{proof}

The remaining obstructions involve surgery and are described by the Rothenberg sequence
\begin{equation}\label{eq:rothenberg}
L^s_{n+1}(\Z G,w)\longrightarrow L^h_{n+1}(\Z G,w)
\xrightarrow{\psi}\tate{n+1}{\Wh(G,w)}
\xrightarrow{\rho}L^s_n(\Z G,w)\xrightarrow{r}L^h_n(\Z G,w).
\end{equation}
Here $r$ is change of decoration from simple to homotopy surgery. The groups $L^s_*$ and $L^h_*$ are Wall's surgery obstruction groups, defined using nonsingular forms and formations on based free modules with simple torsion and on free modules, respectively, and \eqref{eq:rothenberg} is the Ranicki--Rothenberg exact sequence relating them; see \cite[Section~3.2]{NNP23} and the references there. Write $\pi$ for the quotient map from $\J_n(G,w)$ to $\tate{n+1}{\Wh(G,w)}$. We will use the following consequences of the sequence.

\Needspace{7\baselineskip}
\begin{prop}\label[prop]{prop:surgeryfacts}
Let $n\geq5$.
\begin{clist}{(i)}
\item If $f\co N\to M$ is a homotopy equivalence of smooth $n$-manifolds and $\sigma_M^s$ is the simple surgery-obstruction map, defined on the set of smooth normal invariants of $M$, then
\[
\rho\pi\tau(f)\in\im(\sigma_M^s)\cap\ker r.
\]
Consequently, if $\I_n(G,w)=0$, $\psi=0$, and
$\im(\sigma_M^s)\cap\ker r=0$, then every such $f$ is simple.
\item If $G$ is finitely presented and the map $\psi$ in \eqref{eq:rothenberg} is nonzero, there are smooth $n$-manifolds with fundamental group $G$ and orientation character $w$ which are homotopy equivalent but not simple homotopy equivalent.
\end{clist}
\end{prop}

\begin{proof}
Part~(i) is the torsion description of the simple homotopy manifold set in \cite[Theorem~B]{NNP23}. If the three vanishing conditions hold, exactness gives $\pi\tau(f)=0$ and then $\tau(f)=0$. Part~(ii) is \cite[Theorem~7.3]{NNP24}. The construction starts with a smooth thickening of a presentation complex and uses Wall realisation, so it gives smooth manifolds.
\end{proof}

\subsection{Products with an odd-dimensional sphere}
We obtain manifolds with $T(M)=0$ by taking products with an odd-dimensional sphere. The following extends \cite[Theorem~7.6]{NNP24}, which treats the case where the sphere has larger dimension than the other factor. We include the chain-level argument for equal-dimensional factors.

\begin{prop}\label[prop]{prop:product}
Let $B$ be a closed orientable smooth $d$-manifold, where $d\geq3$, and let $j\geq d$ be odd. If $j=d$, suppose in addition that $\pi_1(B)$ is infinite. Then
\[
T(B\times S^j)=\{0\}.
\]
\end{prop}

\begin{proof}
Write $G=\pi_1(B)$ and $R=\Z G$. Choose a finite based cellular chain complex $C=C_*(\wt B)$ concentrated in degrees $0,\ldots,d$. The two-cell structure on $S^j$ gives a based chain complex
\begin{equation}\label{eq:productchains}
D=C_*(\wt{B\times S^j})=C\oplus\Sigma^j C.
\end{equation}
Its basis comes from the product cells, so it determines the simple homotopy type of $B\times S^j$. If $j=d$, the universal cover of $B$ is a connected noncompact orientable $d$-manifold. Hence $H_d(\wt B;\Z)=0$, and $\partial_d\co C_d\to C_{d-1}$ is injective.

Let $f\co B\times S^j\to B\times S^j$ be a homotopy equivalence and let $\theta=f_*\in\Aut(G)$. Regard its chain map as an $R$-linear map from the $\theta$-twisted source. Relative to \eqref{eq:productchains}, it has the form
\begin{equation}\label{eq:triangular}
F=\begin{pmatrix}a&0\\ b&c\end{pmatrix}.
\end{equation}
For $j>d$, the upper-right block is zero by degree considerations. For $j=d$, its only possible component is a map $C_0\to C_d$. The chain-map equation says that its image lies in $\ker\partial_d$, which is zero. Here we regard the lower-right block $c$ as a chain map $C\to C$, before the shift by $j$.

Let $i\co B\to B\times S^j$ and $p\co B\times S^j\to B$ be the standard inclusion and projection, and let $\alpha=pfi$. The block $a$ is its chain map. We first show that $\alpha$ is a homotopy equivalence. It induces $\theta$ on fundamental groups and isomorphisms on universal-cover homology in every degree below $j$, since $f$ does. These are all the possibly nonzero homology groups of $\wt B$: when $j=d$, its top homology is zero. The homological Whitehead theorem on universal covers therefore applies to $\alpha$, so $a$ is a chain homotopy equivalence.

The second summand in \eqref{eq:productchains} is invariant under $F$, and the induced map on the quotient is $a$. The long exact homology sequences therefore show that $c$ is a homology equivalence. Its mapping cone is a bounded acyclic complex of free modules, hence contractible, so $c$ is a chain homotopy equivalence as well. Torsion additivity gives
\begin{equation}\label{eq:producttorsion}
\tau(f)=\tau(a)+(-1)^j\tau(c)=\tau(a)-\tau(c).
\end{equation}

We now compare $\tau(a)$ and $\tau(c)$ using Poincar\'e duality. The cap-product chain equivalence for $B\times S^j$ is off-diagonal in \eqref{eq:productchains}, since the two cells of $S^j$ are dual to each other. Its off-diagonal maps are, up to degree shifts and signs, the cap-product equivalence
\[
\phi\co C^{d-*}\longrightarrow C
\]
for $B$. These maps are simple, since $B$ is a smooth manifold. The same holds after applying $\theta$ to the source coefficients. Naturality of cap product under $f$, applied to the upper-right block, gives
\begin{equation}\label{eq:blockduality}
a\,\phi_{\mathrm{source}}\,c^{d-*}\simeq\pm\phi_{\mathrm{target}}.
\end{equation}
Here $\phi_{\mathrm{source}}$ denotes $\phi$ with $\theta$-twisted coefficients and $\phi_{\mathrm{target}}$ denotes $\phi$ itself. The lower-left block $b$ does not enter this equation. Changes of the displayed signs have zero Whitehead torsion. Taking torsions in \eqref{eq:blockduality}, all in $\Wh(G)$ with the above source identification, gives
\[
\tau(a)+(-1)^d\ol{\tau(c)}=0.
\]
On the other hand, manifold duality for the homotopy equivalence $\alpha$ gives
\[
\tau(a)=(-1)^{d+1}\ol{\tau(a)}.
\]
Together these identities imply $\tau(c)=\tau(a)$. Equation~\eqref{eq:producttorsion} now gives $\tau(f)=0$.
\end{proof}

\begin{corollary}\label[corollary]{cor:infinite-realisation}
Let $G$ be an infinite finitely presented group and let $n\geq10$ be even. There exist orientable smooth $n$-manifolds with fundamental group $G$ which are $h$-cobordant but not simple homotopy equivalent if and only if $\I_n(G)\neq0$.
\end{corollary}

\begin{proof}
Realise $G$ as the fundamental group of a closed orientable smooth $5$-manifold $B$. For example, take the boundary of an orientable smooth $6$-dimensional thickening of a finite presentation complex. The boundary inclusion induces an isomorphism on fundamental groups. Let $M=B\times S^{n-5}$. The integer $n-5$ is odd and at least five, so \cref{prop:product} gives $T(M)=0$. If $\I_n(G)\neq0$, \cref{lem:hcob} now gives the required examples.

Conversely, the torsion of the natural equivalence associated to an $h$-cobordism belongs to $\I_n(G)$. If this group is zero, that equivalence is simple.
\end{proof}

\section{Bass--Heller--Swan decompositions with involution}\label{sec:BHS}
The aim of this section is to compute the Whitehead group with involution for $H\times\Z^k$, where $H$ is finite abelian. Throughout this section, rings are commutative. We first establish the one-variable involution formula and then iterate it.

For a ring $R$, the Bass--Heller--Swan decomposition is
\begin{equation}\label{eq:BHS}
K_q(R[t,t^{-1}])\cong K_{q-1}(R)\oplus K_q(R)\oplus NK_q(R)\oplus NK_q(R).
\end{equation}
The two $NK_q(R)$-summands map to $K_q(R[t,t^{-1}])$ through $R[t]\to R[t,t^{-1}]$, with $t$ sent to $t$ and $t^{-1}$, respectively. The $K_q(R)$-summand is induced by the coefficient inclusion. The $K_{q-1}(R)$-summand is included by the suspension map, given in degree one by
\[
a_0([P])=[t\co R[t,t^{-1}]\otimes_RP\longrightarrow R[t,t^{-1}]\otimes_RP].
\]
We use the nonconnective extension of algebraic $K$-theory in negative degrees. References for \eqref{eq:BHS} and its naturality are \cite{BHS64,Bass68,Wei13}.

\subsection{One Laurent variable}
Suppose that $R$ has an involution. Let $C_q$ be the canonical duality on $K_q(R)$, induced by $P\mapsto P^*=\Hom_R(P,R)$ with the action $(r\varphi)(x)=\varphi(x)\ol r$. Canonical duality satisfies
\[
C_0[P]=[P^*],\qquad C_1[A]=[(\ol A^{\,T})^{-1}]
\]
and preserves products; see \cite[IV, Exercise~7.10]{Wei13}. We use its nonconnective extension and define the degreewise normalisation
\begin{equation}\label{eq:duality-normalisation}
D_q=(-1)^q C_q\qquad(q\in\Z).
\end{equation}

Thus $D_0[P]=[P^*]$ and $D_1[A]=[\ol A^{\,T}]$, the Whitehead convention. Use the same symbols on $NK_q(R)$, with the polynomial variable fixed. Let
\[
\nu_q\co NK_q(R)\longrightarrow NK_q(R)
\]
be induced by $t\mapsto-t$. These two involutions commute. Finally, let
\[
e_{q-1}\co K_{q-1}(R)\longrightarrow K_q(R)
\]
be right multiplication by $[-1]\in K_1(R)$. In degree zero, $e_0[P]=[-\id_P]$. For $S=R[t,t^{-1}]$ and the coefficient map $b$, the suspension in \eqref{eq:BHS} is likewise
\[
a_{q-1}(x)=b(x)\cdot[t].
\]
These product descriptions apply in every integer degree; see \cite[IV, Section~10, especially Theorem~10.2 and Corollary~10.3]{Wei13}.

The following proposition, together with the argument for its proof, is due to Wolfgang L\"uck.

\begin{prop}\label[prop]{prop:lueck}
Extend the involution on $R$ to $R[t,t^{-1}]$ by
$\ol t=\epsilon_1t^{\epsilon_2}$, where $\epsilon_1,\epsilon_2\in\{\pm1\}$. In the coordinates of \eqref{eq:BHS}, the normalised involution $D_q$ is
\[
(x,y,u,v)\longmapsto
\begin{cases}
(D_{q-1}x,D_qy,D_qu,D_qv), &(\epsilon_1,\epsilon_2)=(1,1),\\
(D_{q-1}x,D_qy+e_{q-1}D_{q-1}x,\nu_qD_qu,\nu_qD_qv), &(-1,1),\\
(-D_{q-1}x,D_qy,D_qv,D_qu), &(1,-1),\\
(-D_{q-1}x,D_qy+e_{q-1}D_{q-1}x,\nu_qD_qv,\nu_qD_qu), &(-1,-1).
\end{cases}
\]
\end{prop}

\begin{proof}
Put $S=R[t,t^{-1}]$, and write $D_q^S$ for its duality. Denote the four inclusions in \eqref{eq:BHS} by $a_{q-1}$, $b_q$, $c_q^+$ and $c_q^-$. We compute $D_q^S$ on each of their images.

Extension of scalars commutes with canonical duality, and hence with the normalisation \eqref{eq:duality-normalisation}. This gives
\[
D_q^S b_q=b_qD_q.
\]
Explicitly, the natural scalar-extension identification is
\[
S\otimes_R P^*\xrightarrow{\ \cong\ }(S\otimes_RP)^*,\qquad
v\otimes\varphi\longmapsto\bigl(u\otimes x\longmapsto u\varphi(x)\ol v\bigr).
\]
It is an isomorphism for free modules and hence for their direct summands.

Put $\delta=(1-\epsilon_1)/2$. Since canonical duality sends a unit to the inverse of its conjugate, we have
\[
C_1^S[t]=-[\ol t]=-\epsilon_2[t]-\delta\,b_1[-1].
\]
Multiplicativity, applied with the factors in the displayed order since products in $K$-theory are only graded-commutative, therefore gives
\begin{align*}
C_q^S a_{q-1}(x)
&=b_{q-1}(C_{q-1}x)\cdot C_1^S[t]\\
&=-\epsilon_2a_{q-1}(C_{q-1}x)
  -\delta\,b_qe_{q-1}(C_{q-1}x).
\end{align*}
Multiplying by $(-1)^q$ and using \eqref{eq:duality-normalisation} now yields
\[
D_q^S a_{q-1}
=\epsilon_2a_{q-1}D_{q-1}
+\delta\,b_qe_{q-1}D_{q-1}.
\]

For the Nil-summands, use a separate polynomial variable $z$ and let $j_\pm\co R[z]\to S$ send $z$ to $t^{\pm1}$. Let $\iota_0$ be the coefficient involution on $R[z]$, fixing $z$, and let $\nu$ send $z$ to $-z$. If $\iota_S$ denotes the involution on $S$, then
\[
\iota_Sj_\pm=
\begin{cases}
j_\pm\iota_0\nu^\delta,&\epsilon_2=1,\\
j_\mp\iota_0\nu^\delta,&\epsilon_2=-1.
\end{cases}
\]
To check these identities, it suffices to check coefficients and $z$; the latter is sent to $\epsilon_1t^{\pm\epsilon_2}$. Evaluation at zero commutes with both $\iota_0$ and $\nu$, so their induced maps preserve $NK_q(R)$. Naturality of duality and extension of scalars now gives
\[
D_q^S c_q^\pm=
\begin{cases}
c_q^\pm\nu_q^\delta D_q,&\epsilon_2=1,\\
c_q^\mp\nu_q^\delta D_q,&\epsilon_2=-1.
\end{cases}
\]
Combining the formulas for the coefficient, suspended and Nil-summands gives the four cases in the statement.
\end{proof}

\subsection{Several Laurent variables}
For a functor $F$ from rings to abelian groups, write $NF(R)=\ker(F(R[z])\to F(R))$, where the map is evaluation at $z=0$, and let $N^iF$ denote its $i$-fold iteration. If $H$ is finite abelian, then $R=\Z H$ is an order in a semisimple rational algebra. The negative $K$-theory vanishing results for orders give
\begin{equation}\label{eq:negative-vanishing}
K_{-s}(R)=0\ (s\geq2),\qquad N^iK_{-s}(R)=0\ (i,s\geq1).
\end{equation}
See \cite[XII, Proposition~10.2]{Bass68}. Define
\begin{equation}\label{eq:Nilpackage}
\begin{split}
\Ncal_k(R)={}&\bigoplus_{i=1}^k
\bigl(N^iK_1(R)\bigr)^{2^{i-1}\binom{k}{i}} \,\,\oplus\,\,\bigoplus_{i=1}^{k-1}
\bigl(N^iK_0(R)\bigr)^{2^{i-1}k\binom{k-1}{i}}.
\end{split}
\end{equation}
Empty sums are zero. For an abelian group $A$, let
\[
\E(A)=A\oplus A,\qquad \ol{(a,b)}=(b,a).
\]
Let $P_H$ be $\wt K_0(R)$ with involution $-D_0$, and let $E_H$ be $K_{-1}(R)$ with the involution induced by its twice-suspended inclusion into $\Wh(H\times\Z^2)$.

\begin{thm}\label[thm]{thm:iterated}
Let $H$ be finite abelian and let $k\geq0$. With the standard orientable involutions, there is an isomorphism of abelian groups with involution
\begin{equation}\label{eq:Whdecomp}
\Wh(H\times\Z^k)\cong\Wh(H)\oplus P_H^{\,k}
\oplus E_H^{\,\binom{k}{2}}\oplus\E(\Ncal_k(\Z H)).
\end{equation}
In particular, the underlying abelian group is
\begin{align}\label{eq:Whunderlying}
\Wh(H)\oplus\wt K_0(R)^k\oplus K_{-1}(R)^{\binom{k}{2}}
&\oplus\bigoplus_{i=1}^k\bigl(N^iK_1(R)\bigr)^{2^i\binom{k}{i}}\,\,\oplus\,\,\bigoplus_{i=1}^{k-1}\bigl(N^iK_0(R)\bigr)^{2^ik\binom{k-1}{i}}.
\end{align}
\end{thm}

\begin{proof}
Recall that Bass's contraction of a functor $F$ is $LF(R)=\coker\bigl(F(R[t])\oplus F(R[t^{-1}])\to F(R[t,t^{-1}])\bigr)$, so that \eqref{eq:BHS} reads $K_q(R[t,t^{-1}])\cong LK_q(R)\oplus K_q(R)\oplus NK_q(R)^2$; see \cite[XII]{Bass68}. Bass's contraction operators satisfy $LK_q=K_{q-1}$ and $LN=NL$. Iterating \eqref{eq:BHS} gives $(1+2N+L)^kK_1(R)$. By \eqref{eq:negative-vanishing}, the surviving terms are
\[
(1+2N)^kK_1(R),\qquad k(1+2N)^{k-1}K_0(R),\qquad
\binom{k}{2}K_{-1}(R).
\]
Factoring out the trivial units replaces $K_1(R)$ by $\Wh(H)$ and the $k$ suspended copies of $K_0(R)$ by $\wt K_0(R)$; the class of the trivial unit $t_i$ is the suspension of $[R]$ in the $i$th copy. Expanding the powers of $1+2N$ gives \eqref{eq:Whunderlying}.

Apply \cref{prop:lueck} with $\ol t=t^{-1}$ at each step. A single suspension gives $-D_0$ on the projective term; two suspensions give the indicated involution on $E_H$. Every term containing a Nil-operation is labelled by at least one choice of a positive or negative polynomial variable. Duality reverses all these choices. Indeed, by \cref{prop:lueck} with $(\epsilon_1,\epsilon_2)=(1,-1)$, at each step the involution exchanges the two Nil-summands coming from $R[t_i]$ and $R[t_i^{-1}]$, and preserves the suspended and coefficient summands up to sign. Since at least one polynomial sign is present, no such summand is fixed by this reversal. The summands occur in pairs on which the involution has the form $(a,b)\mapsto(\eta b,\eta^{-1}a)$ for an isomorphism $\eta$. Changing one coordinate identifies this pair with $\E(A)$. Pairing all the terms gives the multiplicities in \eqref{eq:Nilpackage}. This proves \eqref{eq:Whdecomp}.
\end{proof}

\begin{corollary}\label[corollary]{cor:IJdecomp}
Let $H$ be finite abelian and $k\geq0$, and let $R=\Z H$. For every integer $n$,
\begin{align*}
\I_n(H\times\Z^k)&\cong\I_n(H)\oplus\I_n(P_H)^k
\oplus\I_n(E_H)^{\binom{k}{2}}\oplus\Ncal_k(R),\\
\J_n(H\times\Z^k)&\cong\J_n(H)\oplus\J_n(P_H)^k
\oplus\J_n(E_H)^{\binom{k}{2}}\oplus\Ncal_k(R).
\end{align*}
The Tate cohomology is the direct sum of the corresponding Tate groups of the first three terms of \eqref{eq:Whdecomp}.
\end{corollary}

\begin{proof}
For an exchange summand, both $\I_n(\E(A))$ and $\J_n(\E(A))$ are
\[
\{(a,-(-1)^na)\mid a\in A\}\cong A.
\]
Their quotient is zero, in every parity.
\end{proof}

\section{Nil-groups of finite abelian group rings}\label{sec:nil}
The results recalled in \cref{prop:knownnil} reduce the proof of \cref{main:C} to establishing the surjection for $C_p\times C_p$ with $p$ odd. We establish the required excision and first-order $K_2$ results in \cref{subsec:excision,subsec:firstorder} and apply them to construct the quotient in \cref{subsec:charquot}.

\subsection{Excision for subdirect orders}\label{subsec:excision}
We need a Mayer--Vietoris sequence which is exact through $K_2$ and $K_1$. For the subdirect orders considered below, this is due to Martin \cite[Theorems~1.4 and~1.5]{Mar75} (see \cite{Mil71} for the general pullback construction). We give a proof using the birelative obstruction of Geller--Weibel \cite{GW83}.

\Needspace{9\baselineskip}
Let $R\subseteq\Gamma=\prod_{j=1}^s\Gamma_j$ be a unital inclusion of commutative rings. We say that it is \emph{subdirect} if each projection $R\to\Gamma_j$ is surjective. Let $I$ be an ideal of $\Gamma$ contained in $R$. There is a pullback square
\begin{equation}\label{eq:conductor-square}
\begin{tikzcd}[row sep=large,column sep=large]
R\arrow[r]\arrow[d]&\Gamma\arrow[d]\\
A:=R/I\arrow[r]&B:=\Gamma/I.
\end{tikzcd}
\end{equation}

The birelative group $K_1(R,\Gamma,I)$ measures the failure of excision. It sits in an exact sequence
\[
K_2(R,I)\longrightarrow K_2(\Gamma,I)\longrightarrow K_1(R,\Gamma,I)\longrightarrow K_1(R,I)\longrightarrow K_1(\Gamma,I),
\]
so its vanishing gives excision for relative $K_1$ and surjectivity on relative $K_2$.

\begin{lemma}\label[lemma]{lem:subdirect}
For a subdirect inclusion as above,
\[
K_1(R,\Gamma,I)=0.
\]
The same holds after adjoining polynomial variables. In particular, the square \eqref{eq:conductor-square} has a Mayer--Vietoris sequence which is exact in the segment
\[
K_2(\Gamma)\oplus K_2(A)\longrightarrow K_2(B)\longrightarrow K_1(R)
\longrightarrow K_1(\Gamma)\oplus K_1(A)\longrightarrow K_1(B).
\]
\end{lemma}

\begin{proof}
The Geller--Weibel presentation of the birelative group \cite[Theorem~0.2]{GW83}, in the form recalled in \cite[Section~2, equation~(5)]{Wei09}, is generated additively by symbols $b\otimes z$, with $b\in\Gamma/R$ and $z\in I/I^2$, subject to bilinearity and the relations
\begin{equation}\label{eq:GWrelation}
b\otimes cz+c\otimes zb-bc\otimes z=0
\qquad(b,c\in\Gamma,\ z\in I).
\end{equation}
Let $e$ be a component idempotent of $\Gamma$. Setting $b=c=e$ in \eqref{eq:GWrelation}, first with $z=ez$ and then with $z=(1-e)z$, gives
\[
e\otimes ez=0,\qquad e\otimes(1-e)z=0.
\]
Hence $e\otimes z=0$ for every $z$. If $a\in R$, the relation with $b=e$ and $c=a$ then gives $ea\otimes z=0$. Subdirectness says that every element supported on the component $e$ has the form $ea$ with $a\in R$. Summing over components proves that every generator is zero.

The same argument applies after adjoining polynomial variables, since subdirectness and the common-ideal condition are preserved. The vanishing of the birelative group gives excision in relative $K_1$. Combining the relative sequences for the two vertical maps in \eqref{eq:conductor-square} gives the required Mayer--Vietoris sequence.
\end{proof}

\begin{lemma}\label[lemma]{lem:artin}
If $C$ is a commutative Artinian ring, then $\SK_1(C[t])=0$. Thus, if $A\hookrightarrow B$ is an inclusion of commutative Artinian rings, the map $NK_1(A)\to NK_1(B)$ is injective.
\end{lemma}

\begin{proof}
Let $J$ be the nilradical of $C$. Then $J$ is nilpotent and $C/J$ is a finite product of fields. Stable determinant-one matrices over $(C/J)[t]$ are elementary. Lift an elementary factorisation to $C[t]$. The matrix which remains is congruent to the identity modulo $J[t]$. Its diagonal entries are units, so elementary row and column operations reduce it to a diagonal matrix. A diagonal matrix of determinant one is stably elementary. This proves the first assertion (see also \cite[Theorem~3.3]{Mar75}). Consequently, $NK_1(C)$ is the kernel of $C[t]^\times\to C^\times$. An inclusion $A\hookrightarrow B$ is injective on polynomial units and hence on these kernels.
\end{proof}

\begin{prop}\label[prop]{prop:nilcoker}
Suppose that \eqref{eq:conductor-square} is subdirect, $\Gamma$ is regular Noetherian, and $A$ and $B$ are Artinian. Then its boundary map induces an isomorphism
\begin{equation}\label{eq:nilcoker}
\coker\bigl(NK_2(A)\longrightarrow NK_2(B)\bigr)\xrightarrow{\ \cong\ }NK_1(R).
\end{equation}
\end{prop}

\begin{proof}
Apply \cref{lem:subdirect} to the square and its polynomial extension. Taking kernels of evaluation at zero preserves the exact sequence, because evaluation is split by constant polynomials. Regularity gives $NK_2(\Gamma)=NK_1(\Gamma)=0$. The resulting segment is
\[
NK_2(A)\longrightarrow NK_2(B)\longrightarrow NK_1(R)
\longrightarrow NK_1(A)\longrightarrow NK_1(B).
\]
The final map is injective by \cref{lem:artin}.
\end{proof}

\subsection{First-order Dennis--Stein symbols}\label{subsec:firstorder}
For a ring $C$ and an ideal $J$, put
\[
NK_i(C,J)=\ker\bigl(K_i(C[t],J[t])\xrightarrow{\ev_0}K_i(C,J)\bigr).
\]
Taking kernels of evaluation preserves the relative exact sequence, since the constant-polynomial maps give a compatible splitting. We use the Dennis--Stein presentation of relative $K_2$ for nilpotent ideals. This is due to Keune \cite{Keu78}, following the split relative case of van der Kallen--Maazen--Stienstra \cite{KMS75} (see \cite[III, Theorem~5.11.1]{Wei13}).

For $a,b\in C$ with $1-ab$ a unit, there is a Dennis--Stein symbol $\langle a,b\rangle\in K_2(C)$; these symbols generalise Steinberg symbols to pairs of elements which need not be units. We follow the sign convention of \cite[III, Definition~5.11]{Wei13}, and write $K_2$ additively. For an ideal $J$ in the Jacobson radical, the symbols with an entry in $J$ generate the relative group $K_2(C,J)$. We use the same notation for a relative symbol and for its image under the canonical map $K_2(C,J)\to K_2(C)$. In this subsection, a bar denotes reduction modulo $J$, rather than a ring involution, and $\Omega^1_{(C/J)/\Z}$ denotes the module of K\"ahler differentials. The map in the following lemma records a relative class to first order in $J$, that is, modulo $J^2$; we call it the first-order map.

\begin{lemma}\label[lemma]{lem:first-order}
Let $C$ be a commutative ring and let $J$ be a nilpotent ideal. There is a natural surjective homomorphism
\begin{equation}\label{eq:first-order}
\delta_{C,J}\co K_2(C,J)\longrightarrow
(J/J^2)\otimes_{C/J}\Omega^1_{(C/J)/\Z}
\end{equation}
which sends a Dennis--Stein symbol with $a\in J$ to
\[
\delta_{C,J}\langle a,b\rangle=[a]\otimes d\ol b.
\]
If instead $b\in J$, its value is $-[b]\otimes d\ol a$.
\end{lemma}

\begin{proof}
This is the classical first-order map recorded in \cite[III, Exercise~5.14(a)]{Wei13}. For a square-zero split extension with $2$ invertible, it is part of van der Kallen's calculation of the $K_2$ of dual numbers \cite{vdK71}. We check the formulas using the relative symbol presentation. Since $J$ is contained in the Jacobson radical, \cite[III, Theorem~5.11.1(b)]{Wei13} presents $K_2(C,J)$ by symbols $\langle a,b\rangle$ with at least one entry in $J$, subject to the relative Dennis--Stein relations
\begin{align*}
\langle a,b\rangle+\langle b,a\rangle&=0,\\
\langle a,b\rangle+\langle a,c\rangle&=\langle a,b+c-abc\rangle,\\
\langle a,bc\rangle&=\langle ab,c\rangle+\langle ca,b\rangle.
\end{align*}
In the second relation either $a\in J$ or $b,c\in J$; in the third at least one of $a,b,c$ lies in $J$. If both entries of a symbol belong to $J$, both proposed formulas are zero. The first relation is therefore respected. In the second, the correction term disappears either in $C/J$ or in $J/J^2$, so the formula is additive. If $a\in J$, the third relation becomes the Leibniz rule
\[
[a]\otimes d(\ol b\ol c)
=[ab]\otimes d\ol c+[ca]\otimes d\ol b.
\]
If $b\in J$ or $c\in J$, the same rule, together with the minus sign above, verifies the relation. Thus \eqref{eq:first-order} is well-defined. Elementary tensors $[a]\otimes d\ol b$ generate its target and are images of $\langle a,b\rangle$, since $1-ab$ is a unit for $a\in J$. This proves surjectivity. The formulas also prove naturality for homomorphisms of pairs.
\end{proof}

For every prime $p$, including $p=2$, applying \cref{lem:first-order} to dual numbers gives the following quotient of $NK_2$.

\begin{lemma}\label[lemma]{lem:dual-detector}
Let $p$ be a prime and let $D_p=\F_p[\varepsilon]/(\varepsilon^2)$. There is a surjective homomorphism
\begin{equation}\label{eq:dual-detector}
 d_p\co NK_2(D_p)\longrightarrow\F_p[t]
\end{equation}
satisfying
\[
 d_p\langle\varepsilon t^r,t\rangle=t^r\qquad(r\geq0).
\]
\end{lemma}

\begin{proof}
The relative exact sequence for $(D_p,(\varepsilon))$, together with the regularity of $\F_p$, gives an isomorphism
\begin{equation}\label{eq:dual-relative}
NK_2(D_p,(\varepsilon))\xrightarrow{\ \cong\ }NK_2(D_p).
\end{equation}
The adjacent groups are $NK_3(\F_p)=NK_2(\F_p)=0$. Now apply \cref{lem:first-order} to the polynomial pair $(D_p[t],\varepsilon D_p[t])$. The target is
\[
\varepsilon\F_p[t]\otimes_{\F_p[t]}\Omega^1_{\F_p[t]/\Z}
=\varepsilon\F_p[t]\otimes_{\F_p[t]}\F_p[t]dt.
\]
Identify $\varepsilon f(t)\otimes dt$ with $f(t)$, restrict to the relative Nil-group, and use \eqref{eq:dual-relative} to define $d_p$. The symbols in the statement are defined because $\varepsilon^2=0$, and their evaluation at $t=0$ is zero. Their values follow from \eqref{eq:first-order}. They map to a basis of $\F_p[t]$ as an $\F_p$-vector space, so $d_p$ is surjective.
\end{proof}

\subsection{The character quotient}\label{subsec:charquot}
We apply the first-order maps to all $p+1$ nontrivial rational character components. If $x$ and $y$ are the group generators, the first-order image of the ideal $(p,x-1,y-1)$ is spanned by the images of $x-1$ and $y-1$. We will show that the other directions give a quotient of $NK_1(\Z[C_p\times C_p])$.

\begin{thm}\label[thm]{thm:elementarynil}
For every odd prime $p$, there is a surjective homomorphism of abelian groups
\[
\Theta_p\co NK_1(\Z[C_p\times C_p])\longrightarrow\F_p[t]^{\,p-1}.
\]
\end{thm}

\begin{proof}
Write $V=\langle x,y\mid x^p=y^p=[x,y]=1\rangle$, $R=\Z V$, and $O=\Z[\zeta]$, where $\zeta$ is a primitive $p$th root of unity. The nontrivial characters of $V$ with values in $\langle\zeta\rangle$ fall into $p+1$ Galois orbits, one for each line in $\Hom(V,\F_p)\cong\F_p^2$. Hence $\Q V\cong\Q\times\Q(\zeta)^{p+1}$, and the maximal order of $\Q V$ is
\[
\Gamma=\Z\times\prod_{\ell\in\mathbb P^1(\F_p)}O.
\]
Index $\mathbb P^1(\F_p)$ by $\F_p\cup\{\infty\}$, with representatives $(a_\ell,b_\ell)=(1,\ell)$ for $\ell\in\F_p$ and $(a_\infty,b_\infty)=(0,1)$. Take the corresponding character $\chi_\ell$ to send $x$ to $\zeta^{a_\ell}$ and $y$ to $\zeta^{b_\ell}$. Each projection $R\to O$ is surjective, as is the augmentation $R\to\Z$. Thus $R\subseteq\Gamma$ is subdirect.

We have $p^2\Gamma\subseteq R$. Indeed, by Fourier inversion, the coefficient of $g\in V$ in the element of $\Q V$ corresponding to $(u_0,(u_\ell)_\ell)\in\Gamma$ is
\[
\frac{1}{p^2}\left(u_0+\sum_{\ell\in\mathbb P^1(\F_p)}\operatorname{Tr}_{\Q(\zeta)/\Q}\bigl(u_\ell\chi_\ell(g)^{-1}\bigr)\right).
\]
The traces are integers since their arguments are algebraic integers. We may therefore take
\begin{equation}\label{eq:elementary-square}
 I=p^2\Gamma,\qquad A=R/I,\qquad B=\Gamma/I
\end{equation}
in \cref{prop:nilcoker}. Here $I=p^2\Gamma$ is viewed as an ideal of $R$; it is not $p^2R$. The ring $\Gamma$ is regular Noetherian, being a finite product of rings of integers of number fields, and $B$ and its subring $A$ are finite, hence Artinian. We obtain the exact sequence
\begin{equation}\label{eq:elementary-exact}
NK_2(A)\longrightarrow NK_2(B)\xrightarrow{\partial}NK_1(R)\longrightarrow0.
\end{equation}

We first construct maps from $NK_2(B)$ to copies of $\F_p[t]$. Let $\lambda=\zeta-1$. For each nontrivial character component, projection to that component gives a ring homomorphism
\begin{equation}\label{eq:dual-characters}
\rho_\ell\co B\longrightarrow D_p,
\qquad \zeta\longmapsto1+\varepsilon.
\end{equation}
This is well-defined because
\[
\Phi_p(1+\varepsilon)
=p+\frac{p(p-1)}2\varepsilon=0
\quad\text{in }D_p,
\]
where $p$ is odd. Equivalently, $\rho_\ell$ is the projection $B\to O/p^2O$ followed by $O/p^2O\to O/\lambda^2O\cong D_p$, $\lambda\mapsto\varepsilon$; here $p\in\lambda^2O$, since $p$ is a unit times $\lambda^{p-1}$ and $p\geq3$. The restriction to $A$ satisfies
\begin{equation}\label{eq:generator-directions}
\rho_\ell(x)=1+a_\ell\varepsilon,\qquad
\rho_\ell(y)=1+b_\ell\varepsilon.
\end{equation}
Applying \cref{lem:dual-detector} componentwise defines
\[
 F=(d_p(\rho_\ell)_*)_\ell\co NK_2(B)\longrightarrow\F_p[t]^{p+1}.
\]
Let
\begin{equation}\label{eq:direction-space}
 v_x=(a_\ell)_\ell,\qquad v_y=(b_\ell)_\ell,
 \qquad W=\langle v_x,v_y\rangle_{\F_p}\subseteq\F_p^{p+1}.
\end{equation}
The vectors $v_x$ and $v_y$ are linearly independent. Let $W[t]=W\otimes_{\F_p}\F_p[t]$. The surjective map
\begin{equation}\label{eq:explicit-quotient}
q\co\F_p[t]^{p+1}\longrightarrow\F_p[t]^{p-1},\qquad
q(z)_a=z_a-z_0-a z_\infty\quad(a\in\F_p^\times)
\end{equation}
has kernel $W[t]$: the equation $q(z)=0$ says that $z=z_0v_x+z_\infty v_y$.

To obtain a map from the cokernel in \eqref{eq:elementary-exact}, we claim that $F$ takes the image of $NK_2(A)$ into $W[t]$. The ring $A$ is finite local, with residue field $\F_p$ and maximal ideal
\[
\mathfrak m=(p,x-1,y-1)A.
\]
Indeed, $p^2A=0$ and $A/pA$ is a quotient of the local ring $\F_pV$, whilst augmentation gives the residue map. Since $NK_2(\F_p)=0$, the relative exact sequence gives a surjection
\begin{equation}\label{eq:relative-lift}
NK_2(A,\mathfrak m)\longrightarrow NK_2(A).
\end{equation}
Let $z\in NK_2(A)$ and choose a lift through \eqref{eq:relative-lift}. The restriction of each $\rho_\ell$ to $A$ gives a map of pairs $(A,\mathfrak m)\to(D_p,(\varepsilon))$ inducing the identity on residue fields. Since $A$ is Artinian local, $\mathfrak m$ is nilpotent. We apply \cref{lem:first-order} to the polynomial pairs $(A[t],\mathfrak m[t])$ and $(D_p[t],\varepsilon D_p[t])$. Using the identifications
\[
\mathfrak m[t]/\mathfrak m[t]^2\cong(\mathfrak m/\mathfrak m^2)\otimes_{\F_p}\F_p[t],\qquad
\Omega^1_{\F_p[t]/\Z}=\F_p[t]dt,
\]
we obtain, by naturality of \eqref{eq:first-order}, the map
\begin{equation}\label{eq:cotangent-source}
(\mathfrak m/\mathfrak m^2)\otimes_{\F_p}\F_p[t]dt
\longrightarrow\F_p[t]^{p+1}dt.
\end{equation}
The classes of $p,x-1,y-1$ generate $\mathfrak m/\mathfrak m^2$. Under the map on cotangent spaces induced by all the $\rho_\ell$, their images are $0,v_x\varepsilon,v_y\varepsilon$, respectively, by \eqref{eq:generator-directions}. Identifying $\varepsilon f(t)\otimes dt$ with $f(t)dt$ in each component, we see that the image of \eqref{eq:cotangent-source} is contained in $W[t]dt$. Applying this map to the first-order image of the relative lift of $z$ computes, by \eqref{eq:dual-relative}, the value of $F$ on the image of $z$ in $NK_2(B)$. This proves the claim.

The claim and \eqref{eq:elementary-exact} give a well-defined homomorphism
\begin{equation}\label{eq:theta-p}
\Theta_p\co NK_1(R)\longrightarrow\F_p[t]^{p-1},
\qquad \Theta_p(\partial z)=q(F(z)).
\end{equation}
It remains to prove surjectivity. For each $\ell$, let $\lambda_\ell\in B$ equal $\lambda$ on the $\ell$th nontrivial component and zero elsewhere. It is nilpotent: $p$ is a unit times $\lambda^{p-1}$ in $O$, so $\lambda^{2(p-1)}=0$ modulo $p^2O$. For every $r\geq0$ the symbol
\begin{equation}\label{eq:witness-symbols}
 z_{\ell,r}=\langle\lambda_\ell t^r,t\rangle\in NK_2(B)
\end{equation}
is therefore defined. It belongs to the Nil-group because its evaluation at zero has a zero second entry. Under $\rho_\ell$ it becomes $\langle\varepsilon t^r,t\rangle$, and under the other $\rho_j$ it is zero. Hence
\[
 F(z_{\ell,r})=t^r\mathbf e_\ell,
\]
where $\mathbf e_\ell$ is the coordinate vector in $\F_p^{p+1}$. For $a\in\F_p^\times$, equation~\eqref{eq:explicit-quotient} therefore gives
\[
\Theta_p(\partial z_{a,r})=t^r\mathbf e_a\in\F_p[t]^{p-1}.
\]
These classes generate the target additively, proving surjectivity.
\end{proof}

\subsection{The vanishing criterion}
We now pass from $C_p\times C_p$ to arbitrary finite abelian groups, using the following results of Martin, Weibel and Harmon.

\begin{prop}\label[prop]{prop:knownnil}
\begin{clist}{(i)}
\item If $H\twoheadrightarrow H'$ is an epimorphism of finite abelian groups, then $NK_1(\Z H)\to NK_1(\Z H')$ is surjective.
\item For every odd prime $p$, $NK_1(\Z C_{p^2})\neq0$. Also $NK_1(\Z C_4)\neq0$ and $NK_1(\Z[C_2\times C_2])\neq0$.
\item If $H$ is a finite group of square-free order, then $N^iK_1(\Z H)=N^iK_0(\Z H)=0$ for every $i\geq1$.
\end{clist}
\end{prop}

\begin{proof}
Part~(i) is \cite[Theorem~3.6]{Mar75}. The odd-primary assertion in~(ii) is \cite[Theorem~B and Section~3]{Mar75}; the two $2$-primary assertions are \cite[Theorems~1.4 and~1.3]{Wei09}. Part~(iii) is \cite[Corollary~6 and the subsequent remark]{Har87}. The latter remark explicitly includes $NK_0$.
\end{proof}

\begin{proof}[Proof of \cref{main:C}]
If $|H|$ is square-free, \cref{prop:knownnil}\,(iii) gives the assertion. Otherwise choose a prime $p$ such that the Sylow $p$-subgroup of $H$ has order at least $p^2$. The structure theorem for finite abelian groups gives a quotient of $H$ isomorphic to either $C_{p^2}$ or $C_p\times C_p$. The target has nonzero $NK_1$ by \cref{thm:elementarynil} and \cref{prop:knownnil}\,(ii). Surjectivity in \cref{prop:knownnil}\,(i) gives $NK_1(\Z H)\neq0$. The final assertion of \cref{main:C} is \cref{thm:elementarynil}.
\end{proof}

\begin{corollary}\label[corollary]{cor:nonsquarefreeI}
Let $H$ be finite abelian of order which is not square-free, and let $k\geq1$. Then $\I_n(H\times\Z^k)\neq0$ for every integer $n$.
\end{corollary}

\begin{proof}
By \cref{main:C}, $NK_1(\Z H)\neq0$. The exchange summand $\E(NK_1(\Z H))$ in \cref{thm:iterated} contributes a copy of this group to $\I_n(H\times\Z^k)$ by \cref{cor:IJdecomp}.
\end{proof}

\subsection{An explicit $NK_0$ class}
We also give an explicit class in the $NK_0$-terms of \cref{thm:iterated}. This is an application of the Traverso--Swan criterion for invariance of the Picard group under polynomial extension \cite{Swa80}, using the patching construction in \cite[I, Theorem~3.11 and its proof]{Wei13}. The class is not needed for \cref{main:A}, where \cref{main:C} suffices.

\begin{prop}\label[prop]{prop:NK0}
Let $H$ be finite abelian. If $p^2$ divides $|H|$, then $NK_0(\Z H)\neq0$.
\end{prop}

\begin{proof}
Put $R=\Z H$, $N_H=\sum_{h\in H}h$, and $b=N_H/p\in\Q H$. Then $b\notin R$, whereas
\[
b^2=\frac{|H|}{p^2}N_H\in R,\qquad
b^3=\frac{|H|^2}{p^3}N_H\in R.
\]
Let $S=R[b]$ and $J=b^2S$. Since $S=R+Rb$, we have $J=b^2R+b^3R\subseteq R$. The corresponding Milnor square has lower-right corner $S/J$, in which $b^2=0$. Thus $1+bt$ is a unit of $(S/J)[t]$.

Patch the trivial rank-one modules over $S[t]$ and $(R/J)[t]$ using $1+bt$. This gives an invertible $R[t]$-module $L$ whose evaluation at $t=0$ is trivial.

We claim that $L$ itself is nontrivial. Otherwise, the units--Pic Mayer--Vietoris sequence for the square would express $1+bt$ as a product of units coming from $S[t]$ and $(R/J)[t]$ (see \cite[I, Section~3]{Wei13}). The ring $S\subseteq\Q H$ is reduced, so every unit of $S[t]$ is constant. Evaluation at zero then shows that this constant, modulo $J$, belongs to $(R/J)^\times$. It follows that $1+bt$ lies in $(R/J)[t]$, whence $b\bmod J\in R/J$. Since $J\subseteq R$, this implies $b\in R$, a contradiction. Finally, $[L]-[R[t]]$ is a nonzero element of $NK_0(R)$, since the determinant $K_0(R[t])\to\Pic(R[t])$ sends it to the nontrivial class of $L$.
\end{proof}

\section{Finite abelian fundamental groups}\label{sec:finite}
We now prove the finite-group part of \cref{main:A}. For finite abelian groups, the involution gives $\I_n=0$ in even dimensions, but possible two-torsion in the Whitehead group must still be ruled out as the torsion of a homotopy equivalence. We use the surgery obstruction map to prove the following stronger result.

\begin{thm}\label[thm]{thm:finite}
Let $n\geq6$ be even and let $H$ be finite abelian. Every homotopy equivalence between closed orientable smooth $n$-manifolds with fundamental group $H$ is simple.
\end{thm}

By \cref{prop:surgeryfacts}, it suffices to show that $\psi=0$ and that $\im\sigma_M^s\cap\ker r=0$. We first recall the $2$-local form of the surgery obstruction map for finite groups, and then the surgery-group calculations used for these two assertions; see \cite{TW79,TW80} and \cite{Ran92}.

Localised at two, $G/\TOP$ is a product of Eilenberg--MacLane spaces $K(\Z_{(2)},4j)$ and $K(\F_2,4j-2)$, so a normal invariant of $M$ is described $2$-locally by cohomology classes of $M$ in these degrees; for smooth $M$ one first composes with $G/O\to G/\TOP$. The Taylor--Williams characteristic-class formula \cite[Theorem~1.1]{TW80} combines these classes with the $L$-class and Wu classes of $M$ before capping with $[M]$ and pushing forward along the classifying map $M\to BH$. It follows that the $2$-local surgery obstruction lies in the sum of the images of the homomorphisms
\[
\ell_i\co H_i(H;\Z_{(2)})\longrightarrow L_i(\Z H)_{(2)},\qquad
\kappa_i\co H_i(H;\F_2)\longrightarrow L_{i+2}(\Z H)_{(2)},
\]
with the indices of the $L$-groups taken modulo four. Superscripts $s$ and $h$ indicate the decoration of the target. The degree-zero maps $\ell_0$ and $\kappa_0$ record the simply connected signature and Arf invariant, and $\kappa_i$ is the codimension-$i$ Arf invariant.

\begin{prop}\label[prop]{prop:finite-input}
Let $H$ be finite abelian, equipped with the trivial orientation character.
\begin{clist}{(i)}
\item The involution on $\Wh(H)$ is trivial, and
$L^s_{2r+1}(\Z H)\to L^h_{2r+1}(\Z H)$ is surjective.
\item The positive-degree index homomorphisms
$\ell_i^s\co H_i(H;\Z_{(2)})\to L_i^s(\Z H)_{(2)}$ vanish. The homomorphisms
$\kappa_i^s\co H_i(H;\F_2)\to L_{i+2}^s(\Z H)_{(2)}$ vanish for even $i\geq4$.
\item The codimension-two homomorphisms satisfy
\[
\ker\kappa_2^s(H)=\ker\kappa_2^h(H).
\]
The degree-zero homomorphisms $\ell_0$ and $\kappa_0$ are the point-signature and point-Arf contributions, respectively, and augmentation detects them.
\end{clist}
\end{prop}

\begin{proof}
The first assertion of~(i) is Bak's theorem on the involution \cite{Bak77}; the second is \cite[Theorems~6 and~7]{Bak76} (see also the explicit formulation in \cite[Section~7]{JK15}). For~(ii), use the simple surgery-obstruction calculations of Taylor--Williams \cite[Theorem~1.2]{TW80}. The even-dimensional part of their calculation and its use in comparing simple and homotopy surgery are also explained in \cite[Section~7]{JK15}.

For~(iii), we give the finite-group argument of \cite[Section~7]{JK15}; the comparison is also stated in \cite[Lemma~4.10]{KNV25}. Let $P$ be an abelian $2$-group and let $P[2]$ be its subgroup of elements of order at most two. Taylor--Williams \cite[Theorem~5.5]{TW80} give
\[
\ker\kappa_2^h(P)=\im\bigl(H_2(P[2];\F_2)\longrightarrow H_2(P;\F_2)\bigr),
\]
and \cite[Lemma~5.2]{TW80} gives $\kappa_2^s(P[2])=0$. By naturality, every element of $\ker\kappa_2^h(P)$ therefore lies in $\ker\kappa_2^s(P)$. The reverse inclusion follows by composing $\kappa_2^s(P)$ with change of decoration. This proves the required equality.

To pass from $P$ to $H=P\times Q$ with $|Q|$ odd, the inclusion and projection of $P$ induce inverse isomorphisms in positive-degree homology with $\Z_{(2)}$ or $\F_2$ coefficients. Naturality therefore gives the same vanishing and kernel statements for $H$. The assertions about the degree-zero terms follow from augmentation and the simply connected surgery groups.
\end{proof}

\begin{lemma}\label[lemma]{lem:assembly-intersection}
Let $M$ be a closed orientable smooth manifold of even dimension $n\geq6$ with finite abelian fundamental group $H$. Then
\[
\im(\sigma_M^s)\cap\ker\bigl(L_n^s(\Z H)\longrightarrow L_n^h(\Z H)\bigr)=0.
\]
\end{lemma}

\begin{proof}
We first work after localisation at two. By the description recalled before \cref{prop:finite-input}, and by \cref{prop:finite-input} itself, if $n\equiv0\pmod4$, every class in the surgery-obstruction image is of the form
\begin{equation}\label{eq:assemblyform}
\ell_0(a)+\kappa_2^s(b).
\end{equation}
Here $a\in H_0(H;\Z_{(2)})$ and $b\in H_2(H;\F_2)$. If $n\equiv2\pmod4$, the surgery-obstruction image is contained in the point-Arf contribution $\im\kappa_0$.

Suppose a class in \eqref{eq:assemblyform} maps to zero in $L_n^h(\Z H)_{(2)}$. Apply augmentation $H\to1$. It annihilates the positive-degree homology term and detects the point-signature term. Hence $a=0$. We are left with $\kappa_2^h(b)=0$, which implies $\kappa_2^s(b)=0$ by \cref{prop:finite-input}\,(iii). In dimension $2$ modulo $4$, augmentation detects the only remaining term, and gives the same conclusion. This proves the intersection statement after localisation at two.

To recover the integral statement, $\ker r$ in \eqref{eq:rothenberg} is an image of Tate cohomology and hence is annihilated by two. Localisation at two is injective on this subgroup, so the integral intersection also vanishes.
\end{proof}

\begin{proof}[Proof of \cref{thm:finite}]
Let $f\co N\to M$ be a homotopy equivalence and let $z=\tau(f)$. By \cref{prop:finite-input}\,(i), $\I_n(H)=0$ and the map $\psi$ in \eqref{eq:rothenberg} is zero. By \cref{lem:assembly-intersection}, $\im\sigma_M^s\cap\ker r=0$. Apply \cref{prop:surgeryfacts}\,(i) to conclude that $z=0$.
\end{proof}

\section{The remaining cyclic calculations}\label{sec:cyclic}
For $G=H\times\Z^k$ with $k\geq1$, \cref{cor:nonsquarefreeI} settles the case where $|H|$ is not square-free. If $|H|$ is square-free, then $H$ is cyclic and the Nil-terms vanish. We now recall the projective-class-group calculations for these cyclic groups, determine the required negative-$K$-theory involutions, and treat the remaining cases using the Rothenberg map.

\subsection{Projective class groups}
For the remainder of the article, let
\[
\begin{split}
\Sone&=\{1,2,3,5,6,7,10,11,13,14,17,19\},\\
\Stwo&=\{1,2,3,5,7,11,13,17,19\}.
\end{split}
\]
These are the sets of orders appearing in parts~(ii) and~(iii) of \cref{main:A}.

For $m\geq1$, let $P_m=\wt K_0(\Z C_m)$ with the involution induced by its inclusion in $\Wh(C_m\times\Z)$, as in \cref{thm:iterated}. The following calculation is \cite[Theorem~11.1 and Proposition~11.10]{NNP23}.

\Needspace{14\baselineskip}
\begin{prop}\label[prop]{prop:cyclicpic}
Let $m$ be square-free. Then
\[
\I_0(P_m)=0\quad\Longleftrightarrow\quad m\in\Sone\cup\{15,29\}.
\]
For the integers on the right,
\[
\J_0(P_m)\cong
\begin{cases}
0,&m\in\Sone,\\
\Z/2,&m=15,\\
(\Z/2)^3,&m=29.
\end{cases}
\]
\end{prop}

\begin{proof}
For $m\geq2$, the equivalence and the vanishing of $\J_0(P_m)$ for $m\in\Sone$ are \cite[Theorem~11.1]{NNP23}, and the groups for $m=15,29$ are \cite[Proposition~11.10]{NNP23}. The involution used there is the standard involution $[P]\mapsto-[P^*]$ on $\wt K_0(\Z C_m)$, which is the involution on $P_m$ by \cref{thm:iterated}. Finally, $P_1=\wt K_0(\Z)=0$.
\end{proof}

\subsection{The negative summand and its involution}
For $C_6$, $C_{10}$ and $C_{14}$, the $K_{-1}$-summand in \cref{thm:iterated} is nonzero when $k\geq2$. We use the groups recorded in Lehner's tables \cite[Table~1]{Leh24}, based on Carter's theorem \cite{Car80}; earlier cyclic-group computations appear in Magurn \cite{Mag13} (see \cite[Section~1]{Leh24}). To determine their contribution to $\I_0$, we must also compute the involution. For this we use the conductor-graph description below.

Let $R$ be a commutative order, let $\Gamma$ be its maximal order, and choose a common conductor ideal $I$, that is, an ideal of $\Gamma$ contained in $R$ and of finite index in $\Gamma$. Let $A=R/I$ and $B=\Gamma/I$. Both rings are finite, hence Artinian. The negative Mayer--Vietoris sequence identifies
\begin{equation}\label{eq:negcoker}
K_{-1}(R)=\coker\bigl(K_0(\Gamma)\oplus K_0(A)\longrightarrow K_0(B)\bigr).
\end{equation}
Here we use that $K_{-1}(\Gamma)=0$, as $\Gamma$ is regular, and $K_{-1}(A)=0$, as $A$ is Artinian. The groups $K_0(A)$ and $K_0(B)$ are free on their connected components. The image of $K_0(\Gamma)$ in $K_0(B)$ depends only on the ranks on the components of $\Gamma$, since its Picard subgroup maps to zero.

Define a bipartite graph $\mathcal G$ whose vertices are the components of $\Gamma$ and $A$, and whose edges are the components of $B$. Each edge joins the two components which map to it. Then \eqref{eq:negcoker} is the integral first cohomology of this graph. This is the commutative-order form of the negative $K$-theory calculation of Bass and Carter \cite[XII, Section~10]{Bass68}, \cite{Car80}.

\begin{lemma}\label[lemma]{lem:negative-sign}
Suppose that a ring involution of $R$ preserves the above square, and let $\sigma$ denote its covariant action on the graph quotient \eqref{eq:negcoker}. On the twice-suspended summand
\[
K_{-1}(R)\subseteq K_1(R[s,s^{-1},t,t^{-1}]),\qquad
\ol s=s^{-1},\quad\ol t=t^{-1},
\]
the Whitehead involution is $-\sigma$.
\end{lemma}

\begin{proof}
We write $\iota$ for the involution, $C_0[P]=[P^*]$, and $C_1[u]=[\iota(u)^{-1}]$ for a unit $u$, as in \cref{sec:BHS}. Adjoining $s^{\pm1}$ to every corner of the conductor square gives a Milnor square for $R[s,s^{-1}]$ which is preserved by the involution, with $\ol s=s^{-1}$. For a unit $u$ of $B[s,s^{-1}]$, let $M(u)$ be the rank-one projective module obtained by patching the trivial modules over $\Gamma[s,s^{-1}]$ and $A[s,s^{-1}]$ along $u$. Then $M(u)\otimes M(v)\cong M(uv)$, and extension of scalars along $\iota$ gives $\iota^*M(u)\cong M(\iota(u))$. Since $M(u)$ is invertible, its dual is obtained from its inverse by extension of scalars along $\iota$, so
\[
M(u)^*\cong M(\iota(u)^{-1}).
\]

Let $a=(a_e)\in K_0(B)$ be an integer vector on the components, and let $s^a$ be the unit of $B[s,s^{-1}]$ whose $e$th component is $s^{a_e}$. Under the identification of $K_{-1}(R)$ with the cokernel of $K_0(R[s])\oplus K_0(R[s^{-1}])\to K_0(R[s,s^{-1}])$, the class of $a$ in \eqref{eq:negcoker} corresponds to the class of $[M(s^a)]$ \cite[XII]{Bass68}. The involution exchanges $R[s]$ and $R[s^{-1}]$, so it preserves this cokernel. It sends the component $e$ to $\sigma(e)$ and $s$ to $s^{-1}$, so $\iota(s^a)^{-1}=s^{\sigma(a)}$. Hence $C_0$ acts as $\sigma$ on the once-suspended summand. Any sign in the identification of $K_{-1}(R)$ occurs on both sides and does not affect this conclusion.

For the second suspension, let $P$ be a finitely generated projective $R[s,s^{-1}]$-module, so that $a_0[P]$ is the class of multiplication by $t$ on $P[t,t^{-1}]$. Its image under the Whitehead involution is the class of the dual map on $P^*[t,t^{-1}]$. For $\varphi\in P^*$ we have $\varphi(tx)=t\varphi(x)=(\ol t\cdot\varphi)(x)$, so the dual map is multiplication by $\ol t=t^{-1}$. Therefore $\ol{a_0[P]}=[t^{-1}]=-a_0[P^*]$, and the Whitehead involution on the twice-suspended summand is $-\sigma$.
\end{proof}

\begin{remark}\label[remark]{rem:sign-check}
For $R=\Z H$, applying the last step of the proof to a projective $R$-module $P$ shows that the involution on the summand $\wt K_0(R)\subseteq\Wh(H\times\Z)$ is $[P]\mapsto-[P^*]$. This is the standard involution used in \cite[Theorem~5.9]{NNP23}, so the conventions of \cref{lem:negative-sign} agree with those used for $P_m$ in \cref{prop:cyclicpic}. The sign in \cref{lem:negative-sign} is essential for $m=6,10$ in \cref{prop:smallnegative}: there $\sigma=\id$, and with the opposite sign $E_{C_m}$ would contribute to neither $\I_0$ nor $\J_0$.
\end{remark}

\begin{prop}\label[prop]{prop:smallnegative}
For $m=6,10,14$,
\[
K_{-1}(\Z C_6)\cong\Z,\qquad
K_{-1}(\Z C_{10})\cong\Z,\qquad
K_{-1}(\Z C_{14})\cong\Z^2.
\]
In every case the corresponding twice-suspended group $E_{C_m}$ satisfies $\I_0(E_{C_m})\neq0$.
If $m=1$ or $m$ is prime, then $K_{-1}(\Z C_m)=0$.
\end{prop}

\begin{proof}
The three displayed groups are given in \cite[Table~1]{Leh24}. They can also be read off from Carter's formula \cite{Car80}: if every simple component of $\Q G$ is a field, then $K_{-1}(\Z G)$ is free abelian of rank $1-r_\Q+\sum_{p\mid|G|}(r_{\Q_p}-r_{\F_p})$, where $r_F$ is the number of irreducible $F$-representations of $G$. For example, for $G=C_{14}$ one has $r_\Q=4$, $r_{\Q_2}=6$, $r_{\F_2}=3$, $r_{\Q_7}=4$ and $r_{\F_7}=2$, giving rank $2$. For a prime-order cyclic group the same formula gives rank zero (see also \cite[Remark~2.3]{Leh24}). Also $K_{-1}(\Z)=0$.

It remains to check the involution. Write $m=2q$, with $q=3,5,7$, take $I=m\Gamma$, which lies in $\Z C_m$ since $|G|\Gamma\subseteq\Z G$ for every finite abelian group $G$, and let $\sigma$ be the covariant action on the conductor graph described above. By \cref{lem:negative-sign}, the Whitehead involution on $E_{C_m}$ is $-\sigma$. For $q=3,5$, inversion fixes every edge and vertex. Indeed, at a prime $p\mid m$ the residue vertices and the edges correspond to orbits of $\langle p\rangle$ on characters of the $p'$-part of $C_m$ (the edges also record the component of $\Gamma$), and inversion acts by $\chi\mapsto\chi^{-1}$. At $p=q$ the $p'$-part is $C_2$, whose characters are real, and at $p=2$ we have $-1\in\langle2\rangle\leq(\Z/q)^\times$. Hence $\sigma=\id$ and $\I_0(E_{C_m})=2E_{C_m}\neq0$.

For $q=7$, the two nontrivial Frobenius orbits at $2$ are $\{1,2,4\}$ and $\{3,5,6\}$, and inversion exchanges them. The graph has ten edges and nine vertices: four vertices come from the rational components, three from the residue components at $2$, and two from those at $7$; there are six edges at $2$ and four at $7$. Inversion exchanges two pairs of edges and one pair of vertices, fixing the others. Thus its traces on the edge and vertex spaces over $\Q$ are $6$ and $7$. Since the graph is connected, inversion acts as the identity on $H^0$, and its trace on $H^1$ is $6-7+1=0$. Since $H^1$ has dimension two, $\sigma$ has a nonzero fixed vector. After clearing denominators we obtain a nonzero fixed vector in the integral lattice. On that vector $1+\sigma$ is multiplication by two, so $\I_0(E_{C_{14}})\neq0$.
\end{proof}

\begin{remark}
The $+1$- and $-1$-eigenspaces of the involution on $E_{C_{14}}\otimes\Q$ both have dimension one. Thus its equivariant structure differs from that of two copies of the sign representation, although both have nonzero $\I_0$.
\end{remark}

\subsection{The Rothenberg map for the exceptional cyclic groups}
For $m=15,29$, the projective summand has $\I_0(P_m)=0$ but $\J_0(P_m)\neq0$. We use the Rothenberg map to realise the resulting Tate-cohomology classes.

\begin{prop}\label[prop]{prop:psi}
Let $n$ be even and $k\geq1$. For $m=15$ and $m=29$, the map
\[
\psi\co L^h_{n+1}(\Z[C_m\times\Z^k])\longrightarrow
\tate{n+1}{\Wh(C_m\times\Z^k)}
\]
is nonzero. For $m=29$ it is surjective, with target $(\Z/2)^{3k}$.
\end{prop}

\begin{proof}
For $k=1$, the map is surjective for every $m\geq2$ by \cite[Proposition~7.1]{NNP23}. By \cref{prop:knownnil,prop:cyclicpic} and the torsion-freeness of $\Wh(C_m)$, its target for $m=15$ or $29$ is $\J_0(P_m)$, which is nonzero.

For $k>1$, the inclusion $C_m\times\Z\hookrightarrow C_m\times\Z^k$ of the first coordinate circle has a retraction, and both maps preserve the trivial orientation character. By naturality of the Rothenberg sequence, the one-circle Tate group is a direct summand of the $k$-circle Tate group, and its nonzero image under $\psi$ remains nonzero. This proves the first assertion.

For $m=29$, \cref{prop:smallnegative} gives $K_{-1}(\Z C_{29})=0$, and \cref{cor:IJdecomp} identifies the full Tate target with the direct sum of $k$ copies of $\J_0(P_{29})=(\Z/2)^3$. Inclusion of the $i$th coordinate circle maps its projective summand to the $i$th such summand. Applying one-circle surjectivity for each $i$ proves the final assertion.
\end{proof}

\section{Proof of the orientable classification}\label{sec:proofA}
We prove \cref{main:A} by completing the case analysis in \cref{tab:outline}.

\begin{proof}[Proof of \cref{main:A}]
Write $G=H\times\Z^k$, where $H$ is finite abelian. If $k=0$, \cref{thm:finite} proves nonexistence.

Suppose $k\geq1$ and $|H|$ is not square-free. By \cref{cor:nonsquarefreeI}, $\I_n(G)\neq0$. The group $G$ is infinite and finitely presented, so \cref{cor:infinite-realisation} gives the required smooth $n$-manifolds.

It remains to consider $H$ of square-free order. Then $H=C_m$ for a square-free integer $m$, and all iterated Nil-terms vanish by \cref{prop:knownnil}\,(iii). Also, $\Wh(C_m)$ is torsion-free and has trivial involution (see \cite{Oli88}). Thus it contributes neither to $\I_n$ nor to $\J_n$ for even $n$.

Suppose first that $k=1$. If $m\in\Sone$, \cref{prop:cyclicpic} and \cref{cor:IJdecomp} give $\J_n(G)=0$. By \eqref{eq:manifoldduality}, every homotopy equivalence of the manifolds under consideration is then simple.

If $m\notin\Sone\cup\{15,29\}$, the projective summand has nonzero $\I_n$ by \cref{prop:cyclicpic}, and \cref{cor:infinite-realisation} gives examples. For $m=15,29$, \cref{prop:psi} gives $\psi\neq0$, so examples follow from \cref{prop:surgeryfacts}\,(ii). This proves the assertion for $k=1$.

Now let $k\geq2$. If $m\in\Stwo$, then $m=1$ or $m$ is prime. By \cref{prop:smallnegative}, the negative summand is zero. All projective $\J_n$-summands vanish by \cref{prop:cyclicpic}. Hence $\J_n(G)=0$ and there are no examples.

If $m\notin\Sone\cup\{15,29\}$, a projective summand has nonzero $\I_n$ by \cref{prop:cyclicpic}. If $m\in\Sone\setminus\Stwo=\{6,10,14\}$, \cref{prop:smallnegative} gives nonzero $\I_n$ in the twice-suspended negative summand. In both cases \cref{cor:infinite-realisation} gives examples.

The cases $m=15,29$ again follow from \cref{prop:psi} and \cref{prop:surgeryfacts}\,(ii). These cases exhaust all finitely generated abelian groups.
\end{proof}

\begin{remark}
The manifolds are distinguished up to simple homotopy equivalence without fixing a marking of the fundamental group. In the $h$-cobordism constructions, $T(M)=0$ includes self-homotopy equivalences inducing nontrivial automorphisms of $G$. Thus \cref{lem:hcob} rules out every simple homotopy equivalence between the constructed manifolds, not just one respecting a chosen marking.
\end{remark}

\section{Nonorientable cyclic examples}\label{sec:nonorientable}
We prove \cref{main:B} by finding a nonzero element of $\I_0(G,w)$ and a manifold with orientation character $w$ for which $T(M)=0$. Let $m=2^a$ with $a\geq3$, write $G=C_{m}=\langle g\rangle$, and let $w(g)=-1$. The algebraic step uses a Bass cyclic unit (see \cite{Bass68}); the character calculation below shows that the twisted involution gives an element of infinite order in $\I_0(G,w)$.

\begin{lemma}\label[lemma]{lem:bassunit}
Choose a positive integer $r$ such that $3^r\equiv1\pmod{m}$. Then
\begin{equation}\label{eq:bassunit}
u=(1+g+g^2)^r+\frac{1-3^r}{m}\sum_{j=0}^{m-1}g^j
\end{equation}
is a unit of $\Z G$. The class $[u]-\ol{[u]}^{\,w}$ has infinite order in $\Wh(G)$.
\end{lemma}

\begin{proof}
The coefficient in \eqref{eq:bassunit} is integral, and the augmentation of $u$ is one. At every nontrivial $m$th root of unity $\xi$, the value of $u$ is
\[
\left(\frac{1-\xi^3}{1-\xi}\right)^r.
\]
Cubing permutes the nontrivial $m$th roots, since $(3,m)=1$. Therefore the determinant of multiplication by $u$ on the free abelian group $\Z G$ is one. Its integral inverse sends $1$ to an element $v\in\Z G$ with $uv=1$, so $u$ is a unit.

Let $\chi\co G\to\C^\times$ send $g$ to $\zeta_8=\exp(\pi i/4)$. This is a character because $8\mid m$. The homomorphism
\[
\Wh(G)\longrightarrow\R,\qquad
[A]\longmapsto\log|\det\chi(A)|
\]
is well-defined: the absolute value of a trivial unit is one. We have
\[
|\chi(u)|=(1+\sqrt2)^r.
\]
The twisted involution sends $g$ to $-g^{-1}$, which has character value $\zeta_8^3$. Hence
\[
|\chi(\ol u^{\,w})|=(\sqrt2-1)^r=(1+\sqrt2)^{-r}.
\]
The displayed homomorphism takes $[u]-\ol{[u]}^{\,w}$ to
$2r\log(1+\sqrt2)$, which is nonzero. Its class therefore has infinite order.
\end{proof}

We next construct a manifold with $T(M)=0$. We use a sphere-bundle double whose total space has orientation character $w$, whilst its base is orientable.

\begin{prop}\label[prop]{prop:twistedsphere}
Let $X$ be a closed orientable smooth $4$-manifold with finite cyclic fundamental group $G$, and let $w\co G\to\{\pm1\}$ be a homomorphism. Let $\lambda_w\to X$ be its associated real line bundle. For even $n\geq10$, put
\[
M=S(\lambda_w\oplus\R^{n-4}).
\]
Then $\pi_1(M)=G$, the orientation character of $M$ is $w$, and $T(M)=0$.
\end{prop}

\begin{proof}
The vector bundle has rank $n-3$, so its sphere bundle has dimension $n$ and fibre $S^{n-4}$. In particular the fibre is simply connected, and the assertion about $\pi_1$ follows. The stable tangent-bundle formula for a sphere bundle gives the orientation character $w$, since the base is orientable.

Split off one of the trivial lines. Then $M$ is the trivial double $W\cup_{\partial W}W$ of the disc bundle
\[
W=D(\lambda_w\oplus\R^{n-5})\longrightarrow X.
\]
We use the terminology of \cite[Section~7]{NNP24} for the torsion of self-homotopy equivalences of doubles. Its polarisation by the zero section of one half has zero double torsion. Since $n-4>4$, the simple-double torsion formula \cite[Theorem~7.2]{NNP24} applies: every self-homotopy equivalence $f$ has a restriction $\alpha\in\hAut(X)$ and
\begin{equation}\label{eq:doubletorsion}
\tau(f)=\tau(\alpha)-\ol{\tau(\alpha)}^{\,w}.
\end{equation}
The involution in \eqref{eq:doubletorsion} is determined by the orientation character $w$ of the total space.

Since the base $X$ is orientable, manifold duality for $\alpha$ uses the untwisted involution. The latter is trivial on $\Wh(G)$, and $\Wh(G)$ is torsion-free for finite cyclic $G$. Since $X$ has even dimension, \eqref{eq:manifoldduality} gives $2\tau(\alpha)=0$, and hence $\tau(\alpha)=0$. Equation~\eqref{eq:doubletorsion} now gives $\tau(f)=0$.
\end{proof}

\begin{proof}[Proof of \cref{main:B}]
Choose a closed orientable smooth $4$-manifold $X$ with fundamental group $C_{2^a}$. It can be obtained as the boundary of an orientable $5$-dimensional handle thickening of a presentation complex. Let $w$ be the nontrivial orientation character and take $M$ as in \cref{prop:twistedsphere}. Then $M$ is nonorientable and $T(M)=0$. By \cref{lem:bassunit}, $\I_n(C_{2^a},w)\neq0$ for even $n$. The conclusion follows from \cref{lem:hcob}.
\end{proof}

\renewcommand{\bibliofont}{\footnotesize\setstretch{0.94}}
\bibliographystyle{amsalpha}
\bibliography{biblio}
\end{document}